\documentclass[12pt]{amsart}
\usepackage[margin=1.5in]{geometry}
\usepackage{amsthm,amsmath,amssymb}
\usepackage[T1]{fontenc}
\usepackage{lmodern}
\usepackage{xcolor}
\theoremstyle{plain}
\newtheorem{theorem}{Theorem}[section]
\newtheorem{lemma}[theorem]{Lemma}
\newtheorem{corollary}[theorem]{Corollary}
\theoremstyle{definition}
\newtheorem{remark}[theorem]{Remark}
\numberwithin{equation}{section}
\newcommand*{\QQ}{\mathbb Q}
\newcommand*{\T}{^{\mathsf T}}
\newcommand*{\row}[1]{\mathbf{#1}}
\newcommand*{\x}{\row{x}}
\newcommand*{\stackrows}[2]{\begin{pmatrix}#1\\#2\end{pmatrix}}
\DeclareMathOperator{\SL}{SL}
\usepackage[
  backend=biber,
  style=numeric,
  doi=true,
  url=true,
  giveninits=true,
  isbn=false
]{biblatex}
\usepackage[colorlinks,linkcolor=blue,citecolor=purple,urlcolor=blue]{hyperref}
\title[Explicit unimodular completions on algebraic spheres]
  {Explicit unimodular completions\\ on algebraic spheres}
\author{Peter M\"uller}
\address{Institute of Mathematics, University of W\"urzburg}
\email{peter.mueller@uni-wuerzburg.de}
\dedicatory{Dedicated to Umberto Zannier in honour of his 70th birthday}
\begin{document}
\begin{abstract}
Let $K$ be a field of characteristic different from $2$ and let
$n\ge2$. Suppose that $-1$ is a sum of $2n-1$ squares in $K$.
We give an elementary construction of an $n\times n$ matrix over
$K[X_1,\dots,X_n]$ with first row $(X_1,\dots,X_n)$ and determinant
congruent to $1$ modulo $X_1^2+\dots+X_n^2-1$. We also construct
a nowhere vanishing tangent vector field on the sphere by projecting
an affine-linear row onto the tangent spaces.
\end{abstract}
\subjclass[2020]{Primary 13C10, Secondary 11E25, 19A13}
\keywords{algebraic sphere, nowhere vanishing vector field,
  unimodular completion, sums of squares}
\maketitle
\section{Introduction}

\subsection{Zannier's question}
Fix $n\ge2$ and a field $K$ of characteristic $\ne2$. Let
\[
  R=K[x_1,\dots,x_n]
   =K[X_1,\dots,X_n]/(X_1^2+\dots+X_n^2-1)
\]
be the coordinate ring of the algebraic $(n-1)$-sphere over $K$,
where $x_i$ is the image of $X_i$. A \emph{completion} of the
unimodular row $\x=(x_1,\dots,x_n)$ is a matrix in $\SL_n(R)$
with first row $\x$.

Umberto Zannier asked for which fields $K$ such a completion exists
when $n=3$. He settled the case $K=\QQ_p$ for odd primes $p$
\cite[Remark~1.7]{AnaLev:combing}. In each of these fields $-1$ is
a sum of two squares, and whenever $a^2+b^2=-1$ in $K$,
\[
  \begin{pmatrix}
    x_1 & x_2 & x_3\\
    1 & a & b\\
    0 & bx_1+x_3 & -ax_1-x_2
  \end{pmatrix}\in\SL_3(R).
\]
Over $\QQ_2$, however, four squares are needed to represent $-1$.
Zannier posed the question for this field to numerous mathematicians.
He was also interested in an explicit completion should one exist.

The affirmative answer for $\QQ_2$ follows from a theorem of
Ananyevskiy and Levine~\cite[Corollary~4.3]{AnaLev:combing} on
spheres of arbitrary dimension. In our notation, they proved
that a nowhere vanishing polynomial tangent field exists if and
only if $n$ is even or $-1$ is a sum of $2n-1$ squares in $K$.

\subsection{Tangent fields and completions}\label{s:fields}
We write rows in bold and denote their scalar product by
$\row a\,\row b\T$. Let $\bar K$ be an algebraic closure of $K$ and
let
\[
  S=\{\row a\in\bar K^n\mid\row a\,\row a\T=1\}
\]
be the algebraic unit sphere.

For $\row a\in S$, evaluation at $\row a$ induces a homomorphism
$R\to\bar K$ since $X_1^2+\dots+X_n^2-1$ vanishes at $\row a$.
We write $f(\row a)$ for the image of $f\in R$ and evaluate rows
and matrices entrywise.

The row $\row v\in R^n$ is called a \emph{(polynomial) tangent vector
  field} on the sphere $S$ if $\x\,\row v\T=0$. Moreover, it is called
\emph{nowhere vanishing} if $\row v(\row a)\ne\row 0$ for every
$\row a\in S$.

Since $\x\,\x\T=1$, any $\row w\in R^n$ gives the tangent vector
field \begin{equation}\label{e:field} \row v=\row w-(\x\,\row w\T)\x .
\end{equation}
Note that $\row v$ is nowhere vanishing if and only if $\row a$ and
$\row w(\row a)$ are linearly independent over $\bar K$ for every
$\row a\in S$.

If $M\in\SL_n(R)$ has first two rows $\x$ and $\row w$, then
$\det M(\row a)=1$ for every $\row a\in S$. Hence the field $\row v$
in~\eqref{e:field} is nowhere vanishing.

For $n=3$, the converse holds. Let $\row v$ be a nowhere vanishing
tangent field. Since $\x$ and $\row v$ are independent at every point
of $S$, the three $2\times2$ minors of the matrix with these rows
generate the unit ideal in $R$ by the Nullstellensatz. Hence we can
choose a third row so that expansion along this row gives
determinant~$1$.

Thus for $n=3$ a completion exists if and only if $-1$ is a sum
of four squares in $K$. We may replace $2n-1=5$ by $4$ in the
criterion of Ananyevskiy and Levine since, by Pfister's theorem,
the least number of squares representing $-1$, if finite, is a
power of two.

Starting from a representation of $-1$ by four squares, the author
gave a completion with affine-linear entries for $n=3$
\cite[Theorem~1.2]{mueller___combing}. Ananyevskiy and
Fasel~\cite[Theorem~3.4 and Example~B.3]{AnaFas:vector_fields} later
gave a construction using quaternion algebras.

More generally, Ananyevskiy and
Fasel~\cite[Theorem~7.13]{AnaFas:vector_fields} proved that a smooth
affine quadric of positive even dimension over a perfect field of
characteristic different from $2$ has trivial tangent bundle as soon
as it admits one nowhere vanishing tangent field. For our spheres
this applies when $n$ is odd and $K$ is perfect.

For even $n$ the row $(-x_2,x_1,\dots,-x_n,x_{n-1})$ is a nowhere
vanishing tangent field over every $K$. For $n=2,4,8$ the two-, four- and
eight-square identities give orthogonal matrices over $R$ with
first row $\x$. Dividing the last row by the determinant
gives a completion.

\subsection{The main result}
For $n\ge3$ in characteristic zero, the existence of a completion
under the hypothesis below follows from work of Ananyevskiy and Fasel
(Section~\ref{s:comparison}). We give an explicit construction using
only elementary linear algebra. The affine-linear row $\row w$ used in
the construction also gives a nowhere vanishing tangent field
by~\eqref{e:field}.

\begin{theorem}\label{t:main}
Suppose that $-1$ is a sum of $2n-1$ squares in $K$. There exist
a row $\row p\in K^n$ and a matrix $W\in K^{n\times n}$ of rank at
most two such that both statements below hold for every commutative
$K$-algebra $A$ and every row $\x\in A^n$ with $\x\,\x\T=1$.
\begin{itemize}
\item[(a)] The rows $\x$ and $\row w=\row p+\x W$ are linearly
  independent over $A$.
\item[(b)] The row $\x$ is the first row of a matrix in $\SL_n(A)$.
\end{itemize}
\end{theorem}

Taking $A=R$ in~(b) gives the desired completion. For odd $n$ the
hypothesis is also necessary by the criterion of Ananyevskiy and
Levine. Taking $A=\bar K$ in~(a) gives the following corollary.

\begin{corollary}\label{c:main}
If $-1$ is a sum of $2n-1$ squares in $K$, the sphere admits a
nowhere vanishing polynomial tangent vector field of the
form~\eqref{e:field} with $\row w=\row p+\x W$, where
$\row p\in K^n$ and $W\in K^{n\times n}$ has rank at most two.
\end{corollary}

\subsection{The sum of squares condition}\label{s:comparison}
Let $G$ be the subgroup of $K^\times$ generated by the nonzero
sums of $n$ squares in $K$. Suppose $n\ge3$ and $\operatorname{char}K=0$.
By Ananyevskiy and Fasel~\cite[Theorems~7.3 and~7.13]{AnaFas:vector_fields},
$\x$ admits a completion if $-1\in G$. Their Corollary~4.3 applies
since the projective closure of the sphere is rational by projection
from a $K$-rational point.

Over any $K$, the condition $-1\in G$ is equivalent to our
hypothesis. Indeed, add $1^2$ to a representation of $-1$ by $2n-1$
squares and split the $2n$ squares into two groups of $n$. If
the sums are nonzero, their quotient is $-1$. Otherwise the $n-1$
squares grouped with $1^2$ sum to $-1$.

Conversely, let $N$ be the least power of two with $N\ge n$.
By Pfister's multiplicativity theorem, the nonzero sums of $N$
squares form a group containing $G$. Thus $-1\in G$ implies that
$-1$ is a sum of $N\le2n-1$ squares. Compare the proof of
\cite[Corollary~4.3]{AnaLev:combing}.

\subsection{Acknowledgments}
I thank Umberto Zannier for formulating the question over $\QQ_2$
that motivated this work and for circulating it so widely.

In developing the proof of Theorem~\ref{t:main}, I used \mbox{ChatGPT}
(\mbox{OpenAI}). Starting from my earlier explicit construction
\cite[Theorem~1.2]{mueller___combing}, which I obtained without AI
assistance, ChatGPT identified a pattern that led to the main
construction and suggested several simplifications. I also used
Claude (Anthropic) to review a later draft. I guided the discussions
and revised the proof and its exposition.
\section{The construction}\label{proof}
Let $A$ be a commutative $K$-algebra and let $\x\in A^n$ satisfy
$\x\,\x\T=1$.

For $n=2$ take $\row w=(-x_2,x_1)$. Then
$\det\bigl(\begin{smallmatrix}\x\\ \row w\end{smallmatrix}\bigr)=1$.
Henceforth let $n\ge3$.
\subsection{The data over the ground field}
The two cases differ only in the choice of constants.
\begin{lemma}\label{l:data}
Suppose that $n\ge3$ and $-1$ is a sum of $2n-1$ squares in $K$.
Then there exist orthogonal rows $\row k,\row h\in K^n$ and a
skew-symmetric matrix $J\in K^{n\times n}$ such that, with
\[
  \row p=\row k+\row h,\qquad \alpha=\row h\,\row h\T,\qquad
  \beta=\row p\,\row p\T,
\]
we have $\operatorname{rank}J\le2$, $\row k\,\row k\T\ne0$,
$\alpha\ne0$, $\row kJ=\row 0$ and
$\row hJ^2=\beta\row h$.
\end{lemma}
\begin{proof}
If $-1$ is a sum of $n-1$ squares, choose $\row a\in K^{n-1}$ with
$\row a\,\row a\T=-1$. Take $\row k=\row e_1$, $\row h=(0,\row a)$
and $J=0$, where $\row e_i$ denotes the $i$th standard basis row.
Then $\alpha=-1$ and $\beta=0$.

Suppose now that $-1$ is not a sum of $n-1$ squares. Then
\begin{equation}\label{e:aniso}
  \row v\,\row v\T\ne0\quad
  \text{for every nonzero }\row v\in K^m,\quad 1\le m\le n.
\end{equation}
Indeed, otherwise division by the square of a nonzero entry would
express $-1$ as a sum of at most $n-1$ squares.

Arrange $1$ and the $2n-1$ elements whose squares sum to $-1$
in two rows $\row s,\row t\in K^n$ with $s_1=1$. Put
\[
  \gamma=\row s\,\row s\T=-\row t\,\row t\T,\qquad
  \lambda=\row s\,\row t\T,\qquad \beta=\gamma^2+\lambda^2.
\]
Applying~\eqref{e:aniso} to $\row s$ and then to $(\gamma,\lambda)$
gives $\gamma,\beta\ne0$. The Gram determinant of $\row s,\row t$
is $-\beta$, so they span a nondegenerate plane $U$. In particular
$\row s+\row t\ne\row 0$, and~\eqref{e:aniso} gives
$2\lambda=(\row s+\row t)(\row s+\row t)\T\ne0$.

We seek $\row p\notin U\cup U^\perp$ with $\row p\,\row p\T=\beta$.
One of the rows
\[
  \gamma\row e_1+\lambda\row e_2,\qquad
  \gamma\row e_1-\lambda\row e_2,\qquad
  \gamma\row e_1+\lambda\row e_3
\]
will do. Indeed, the third has scalar product $\gamma^2$ with each
of the first two. If all three belonged to the union, they would lie
in the same summand. Yet they span $\langle\row e_1,\row e_2,\row e_3
\rangle_K$, whereas $\dim U=2$ and $\row e_1\notin U^\perp$
because $s_1=1$.

Write $\row p=\row k+\row h$ with $\row k\in U^\perp$ and
$\row h\in U$. Both summands are nonzero, so~\eqref{e:aniso}
applies to each. The skew-symmetric matrix
$J=\row t\T\row s-\row s\T\row t$ has rank at most two.
We have $\row kJ=\row 0$ and
\[
  \row sJ=\lambda\row s-\gamma\row t,\qquad
  \row tJ=-\gamma\row s-\lambda\row t.
\]
Thus $J^2$ acts on $U$ as multiplication by $\beta$. In particular,
$\row hJ^2=\beta\row h$ and $\row h=\row pJ^2/\beta$.
\end{proof}
We can always start with $\row s,\row t$ as in the second case.
If~\eqref{e:aniso} fails for any row to which we apply it, that
row gives the $n-1$ squares needed in the first case.
\subsection{The affine-linear row}
With the data of Lemma~\ref{l:data}, put
\begin{equation}\label{e:row}
  u=\frac{\x\,\row k\T}{\row k\,\row k\T},\qquad
  \row y=\x+u\row p,\qquad
  \row w=\row p+\row yJ.
\end{equation}
Thus $\row w=\row p+\x W$, where
$W=(I_n+\row k\T\row p/(\row k\,\row k\T))J$ has rank at most two.
As $\row kJ=\row 0$ and $J\T=-J$, we have
$\row w\,\row k\T=\row p\,\row k\T=\row k\,\row k\T$.

Put $\row r=\x-u\row w$. Then $\row r\,\row k\T=0$.
For (a) and (b) we shall express $1$ and $1-u$, respectively,
as scalar products with $\row r$.

Since $\row yJ\row y\T=0$, we have
\begin{equation}\label{e:first}
  \row r\,\row y\T
   =(\x-u\row p)(\x+u\row p)\T=1-\beta u^2.
\end{equation}
Now let $\row d\in K^n$ be any row with $\row dJ^2=\beta\row d$.
Since $J^2$ is symmetric, we have $J^2\row d\T=\beta\row d\T$, and hence
\[
  (I_n-uJ)(I_n+uJ)\row d\T=(1-\beta u^2)\row d\T.
\]
As $\row r=\row y(I_n-uJ)-2u\row p$, this gives
\begin{equation}\label{e:key}
  \row r(I_n+uJ)\row d\T
   =(1-\beta u^2)\row y\,\row d\T-2u\row p(I_n+uJ)\row d\T.
\end{equation}

To pass from $1-\beta u^2$ to $1-\tau u$, we need to subtract
$u(\tau-\beta u)$. For $\tau\in K$ put
$\row d_\tau=\tau\row h+\row hJ$. Then $\row d_\tau J^2=\beta\row d_\tau$.
Since $\row pJ=\row hJ$
and $(\row hJ)(\row hJ)\T=-\alpha\beta$, we have
\[
  \row p(I_n+uJ)\row d_\tau\T
   =(\row p+u\row hJ)(\tau\row h+\row hJ)\T
   =\alpha(\tau-\beta u).
\]
Thus, on putting
\begin{equation}\label{e:c}
  \row c_\tau=
   \Bigl(1-\frac{\row y\,\row d_\tau\T}{2\alpha}\Bigr)\row y
    +\frac{\row d_\tau(I_n-uJ)}{2\alpha},
\end{equation}
we obtain from~\eqref{e:first} and~\eqref{e:key}
\[
  \row r\,\row c_\tau\T
   =(1-\beta u^2)-u(\tau-\beta u)=1-\tau u.
\]

Suppose $a\x+b\row w=\row 0$ with $a,b\in A$. Taking scalar products
with $\row k$ gives $au+b=0$, so $a\row r=\row 0$. But
$\row r\,\row c_0\T=1$, whence $a=0$ and then $b=0$. This proves~(a).

Substituting~\eqref{e:row} into~\eqref{e:field} gives the vector field directly.
\subsection{The completion}
For~(b) we take $\row c=\row c_1$ in~\eqref{e:c}, so that
$\row r\,\row c\T=1-u$.

Since $\row k\,\row k\T\ne0$, we can extend $\row k$ to a basis
of $K^n$ by adjoining a basis of $\row k^\perp$ as the rows of $N$.
Scale one row of $N$ to make the determinant $1$. This is also
an $A$-basis of $A^n$, in which the coefficient of $\row k$ in
a row $\row a$ is $\row a\,\row k\T/(\row k\,\row k\T)$.
Thus $\row r$ and $\row w-\row k$ lie in the $A$-span of the rows of $N$.

Write $\row r=\row zN$ with $\row z\in A^{n-1}$ and put
\[
  L=N-(N\row c\T)\row w,\qquad M=\stackrows{\x}{L}.
\]
Since $\row w+\row zL=\row w+\row r-(1-u)\row w=\x$, elementary
row operations give
\[
  \det M=\det\stackrows{\row w}{L}
        =\det\stackrows{\row w}{N}
        =\det\stackrows{\row k}{N}=1.
\]
This proves Theorem~\ref{t:main}.
\begin{remark}
The entries of both the vector field and the completion are given
by polynomials of total degree at most three in $x_1,\dots,x_n$.
\end{remark}
\printbibliography
\end{document}